\documentclass[11pt]{amsart}
\usepackage[T1]{fontenc}
\usepackage{lmodern,amsmath,amssymb,amsthm,mathtools,booktabs}
\usepackage[margin=1.05in]{geometry}
\usepackage[expansion=false]{microtype}
\usepackage{needspace}
\usepackage[hidelinks]{hyperref}
\newtheorem{mainthm}{Theorem}

\newtheorem{theorem}{Theorem}[section]
\newtheorem{proposition}[theorem]{Proposition}
\newtheorem{lemma}[theorem]{Lemma}
\theoremstyle{remark}
\newtheorem{remark}[theorem]{Remark}
\numberwithin{equation}{section}
\allowdisplaybreaks[2]
\newcommand{\PP}{\mathbb{P}}
\newcommand{\CC}{\mathbb{C}}
\newcommand{\RR}{\mathbb{R}}
\newcommand{\ZZ}{\mathbb{Z}}
\newcommand{\Ric}{\operatorname{Ric}^{\mathrm{Ch}}}
\newcommand{\RmCh}{\operatorname{Rm}^{\mathrm{Ch}}}
\newcommand{\Vol}{\operatorname{Vol}}
\newcommand{\omegaFS}{\omega_{\mathrm{FS}}}
\newcommand{\omegaKE}{\omega_{\mathrm{KE}}}
\newcommand{\Dcur}{\mathcal T}
\newcommand{\reg}{\mathrm{reg}}
\DeclareMathOperator{\tr}{tr}
\DeclareMathOperator{\supp}{supp}
\DeclareMathOperator{\pr}{pr}
\title[Singular sets and collapsing subvarieties]{Singular sets and collapsing subvarieties\\
in the Chern--Ricci flow}
\author{Kefeng Liu}
\address[Kefeng Liu]{Mathematical Sciences Research Center,\newline
Chongqing University of Technology, Chongqing 400054, China}
\email{kefengliu@cqut.edu.cn}
\author{Yang Shen}
\address[Yang Shen]{Mathematical Sciences Research Center,\newline
Chongqing University of Technology, Chongqing 400054, China}
\email{syliuguang2007@163.com}
\author{Liangdi Zhang}
\address[Liangdi Zhang]{Mathematical Sciences Research Center,\newline
Chongqing University of Technology, Chongqing 400054, China}
\email{ldzhang91@163.com}
\date{}
\makeatletter
\@ifundefined{subjclassname@2020}{%
  \@namedef{subjclassname@2020}{\textup{2020} Mathematics Subject Classification}}{}
\makeatother
\hypersetup{pdftitle={Singular sets and collapsing subvarieties in the Chern-Ricci flow},
 pdfauthor={Kefeng Liu, Yang Shen, Liangdi Zhang}}
\begin{document}

\begin{abstract}
We construct finite-time Chern--Ricci flows showing that collapsing
complex subvarieties need not detect curvature singularities.
On every smooth Fano manifold of complex dimension at least two,
the singular set can be nonanalytic while every positive-dimensional
subvariety has positive limiting volume.
On a fixed projective threefold, we construct a family of flows with
prescribed collapsing rational fibers, the same singular set, and
the same volume form at each time. We determine which initial metrics
in this family are Gauduchon and which fibers collapse under their flows.
\end{abstract}
\maketitle

\section{Introduction}

Let $X$ be a compact complex manifold of complex dimension $n$,
with an initial Hermitian metric $\omega_0$. We study the
Chern--Ricci flow
\begin{equation}\label{eq:CR}
 \partial_t\omega(t)=-\Ric(\omega(t)),
 \qquad \omega(0)=\omega_0,\qquad 0\le t<T,
\end{equation}
where $T$ is the maximal existence time. The first Chern--Ricci form is
\begin{equation}\label{eq:chern-ricci}
 \Ric(\omega)=-\sqrt{-1}\partial\bar{\partial}\log\det(g_{j\bar k}),
\end{equation}
where $(g_{j\bar k})$ is the local Hermitian matrix of $\omega$.

For K\"ahler initial metrics, \eqref{eq:CR} is the
K\"ahler--Ricci flow, the K\"ahler version of Hamilton's~\cite{Hamilton}
Ricci flow. Cao~\cite{Cao} used the parabolic complex
Monge--Amp\`ere equation to give a flow proof of
Yau's~\cite{Yau} Calabi--Yau theorem. For Hermitian metrics,
Tosatti and Weinkove~\cite[Corollary~1]{TosattiWeinkoveMA} solved the elliptic
complex Monge--Amp\`ere equation, with a uniquely determined positive
factor multiplying the prescribed volume form. Gill~\cite[Theorem~1.1]{Gill}
proved long-time existence and smooth convergence of the normalized
potential for the parabolic equation with fixed Hermitian background.
With a suitable right-hand side, Gill's equation is \eqref{eq:CR}
when the first Bott--Chern class vanishes.
Tosatti and Weinkove~\cite[Theorem~1.2]{TosattiWeinkoveEvolution}
characterized the maximal existence time for arbitrary Hermitian
initial metrics.

Suppose $T<\infty$. Let $\Sigma$ be the set where Chern curvature
becomes unbounded in every neighborhood as $t\uparrow T$, and let
$\Sigma'$ be the union of the compact irreducible analytic
subvarieties $V$ of positive dimension whose volumes tend to zero.
For $p=\dim_\CC V$, these volumes are
\[
 \Vol_t(V)=\frac1{p!}\int_{V_{\reg}}\omega(t)^p,
\]
where $V_{\reg}$ is the regular locus. The choice $V=X$ is allowed.
Tosatti and Weinkove~\cite[\S6, equation~(6.1)]{TosattiWeinkoveSurvey}
record the general inclusion $\Sigma'\subseteq\Sigma$.
The reverse inclusion would mean that every curvature singularity
is detected by a collapsing complex subvariety. Analyticity of
$\Sigma$ would further constrain the singular set by the complex
structure.

Feldman, Ilmanen and Knopf~\cite[Question~2, \S10]{FeldmanIlmanenKnopf}
asked whether finite-time K\"ahler--Ricci flow singularities form
precisely along analytic subvarieties.
Song and Weinkove~\cite{SongWeinkoveHirzebruch}
described fiber collapse and divisorial contraction on Hirzebruch
surfaces with invariant initial metrics. Song, Sz\'ekelyhidi and
Weinkove~\cite{SongSzekelyhidiWeinkove} proved finite-time fiber
collapse on projective bundles for suitable initial classes.

Song and Weinkove~\cite{SongWeinkoveI,SongWeinkoveII} proved metric
contraction results for exceptional divisors, including contractions
to orbifold points. Song and Tian~\cite{SongTianSingularities}
constructed weak K\"ahler--Ricci flows on projective varieties with
log terminal singularities and proved continuation through divisorial
contractions and flips when these exist. Collins and
Tosatti~\cite[Theorem~1.5]{CollinsTosatti} identified the
finite-time singular set, when the limiting total volume is positive,
with the null locus of the limiting cohomology class. Thus
$\Sigma'=\Sigma$, and this set is analytic.

Sherman and Weinkove~\cite{ShermanWeinkoveKahler,ShermanWeinkove}
established interior derivative estimates under local metric
equivalence for the K\"ahler--Ricci flow and the Chern--Ricci flow
\eqref{eq:CR}, respectively.
Zhang~\cite{ZhangScalar} proved scalar-curvature blowup at a finite
K\"ahler singularity. Gill and Smith~\cite[Theorem~1.1]{GillSmith} obtained
the corresponding result for the Chern scalar curvature of
\eqref{eq:CR}. On complex surfaces, Tosatti and
Weinkove~\cite{TosattiWeinkoveSurfaces} studied contraction of
exceptional curves for Gauduchon initial metrics.
Under their additional assumption that $d\omega_0$ is the pullback
of a smooth three-form on the blowdown surface,
Nie~\cite[Theorem~1.2]{NieWeak} and T\^o~\cite[\S4]{ToWeak} independently continued
the Chern--Ricci flow \eqref{eq:CR} on that surface after contraction.

For a Gauduchon initial metric on a complex surface with positive
limiting total volume, Gill and Smith~\cite[Theorem~1.2]{GillSmith},
using the work of Tosatti and
Weinkove~\cite{TosattiWeinkoveEvolution,TosattiWeinkoveSurfaces},
identified $\Sigma$ with a finite union of disjoint shrinking
$(-1)$-curves. Consequently $\Sigma'=\Sigma$.
Here the Gauduchon condition is
$\sqrt{-1}\partial\bar{\partial}\omega_0=0$. If the total volume tends
to zero, $X$ itself belongs to $\Sigma'$, so equality follows from
$\Sigma'\subseteq\Sigma$.

Tosatti and Weinkove~\cite[Conjecture/Question~6.1]{TosattiWeinkoveSurvey}
formulated the problem as follows.
\begin{quote}\itshape
Let $\omega(t)$ be a solution of the Chern-Ricci flow \eqref{eq:CR} on a
compact complex manifold $M^n$, starting at a Hermitian metric
$\omega$, which develops a singularity at finite time $T$. Then we
have that $\Sigma'=\Sigma$ holds, and furthermore $\Sigma$ is a closed analytic
subvariety of $M$.
\end{quote}
Tosatti and Weinkove~\cite[\S6, paragraph following Conjecture/Question~6.1]{TosattiWeinkoveSurvey}
singled out arbitrary Hermitian initial metrics on complex surfaces as
the next case to consider.

In a public note, Colbrook~\cite{Colbrook2026} constructs a Chern--Ricci
flow \eqref{eq:CR} on the product of a projective line and an elliptic
curve with nonanalytic collapsing locus $\Sigma'$ and a positive
lower bound for the total volume. This disproves the conjunction in
Question~6.1, but the argument does not determine $\Sigma$ or decide
either assertion separately. Theorem~\ref{thm:A} disproves both
assertions separately on every smooth Fano manifold of complex
dimension at least two, with positive limiting total volume.

For general Hermitian initial metrics, several positive results use
bounds on Monge--Amp\`ere masses. Guedj and Lu~\cite{GuedjLu}
studied upper and lower Monge--Amp\`ere volume bounds under complex
Hessian perturbations of nonclosed reference forms.
Dang~\cite[Theorem~A]{DangSingularities} proved smooth convergence
on a Zariski open set under the bounded mass property and uniform
noncollapse of the terminal form. On surfaces,
Dang~\cite[Theorem~C]{Dang} proved analyticity of the singular set
when the regularized lower Monge--Amp\`ere mass of
$\omega_0-T\Ric(\omega_0)$ is positive. This condition controls
volumes under potential perturbations of the terminal form.
The surface examples in Theorem~\ref{thm:A} have positive limiting
volume along the flow and a nonanalytic singular set, so this mass
condition fails.

The Fano case also has an extensive K\"ahler--Ricci flow theory.
For a K\"ahler initial metric in $2\pi c_1(X)$, the unnormalized
flow \eqref{eq:CR} has class $(1-t)2\pi c_1(X)$ and collapses
the total volume at $t=1$. The rescaled metrics
$\widetilde\omega(s)=e^s\omega(1-e^{-s})$ solve the normalized
K\"ahler--Ricci flow. When a Fano manifold admits a K\"ahler--Einstein
metric, Tian and Zhu~\cite{TianZhu} proved smooth convergence of
this normalized flow in the Cheeger--Gromov sense.
Chen, Sun and Wang~\cite{ChenSunWang} used compactness of the normalized
K\"ahler--Ricci flow to obtain K\"ahler--Einstein metrics on K-stable Fano manifolds.
For Hermitian initial metrics, Theorem~\ref{thm:A} gives finite-time
singularities with positive limiting total volume.

Recall that $X$ is Fano when its anticanonical bundle is ample.
For a family indexed by $\varepsilon$, let $T_\varepsilon$,
$\Sigma_\varepsilon$ and $\Sigma'_\varepsilon$ denote its maximal
time, singular set and collapsing locus. Write $d_{\mathrm H,\theta}$
for Hausdorff distance with respect to a K\"ahler form $\theta$.

\Needspace{13\baselineskip}
\begin{mainthm}\label{thm:A}
Every smooth Fano manifold $X$ of complex dimension $n\ge2$ admits
a nonempty compact set $E\subsetneq X$ such that, for any K\"ahler
form $\theta\in2\pi c_1(X)$ and smooth $f\ge0$ with $f^{-1}(0)=E$,
the Chern--Ricci flow \eqref{eq:CR} with initial Hermitian metric
$(f+\varepsilon)\theta$ satisfies, for all sufficiently small $\varepsilon>0$,
\[
 T_\varepsilon=\varepsilon,\qquad
 \Sigma'_\varepsilon=\varnothing,\qquad
 E\subseteq\Sigma_\varepsilon\subsetneq X.
\]
Every positive-dimensional irreducible analytic subvariety of $X$
has positive limiting volume, $\Sigma_\varepsilon$ is nonanalytic, and
\[
 d_{\mathrm H,\theta}(\Sigma_\varepsilon,E)\longrightarrow0
 \qquad(\varepsilon\downarrow0).
\]
\end{mainthm}

No K\"ahler--Einstein metric is required.
The initial metrics in Theorem~\ref{thm:A} are not Gauduchon in any
dimension $n\ge2$. Since $\theta$ is K\"ahler,
\[
 \sqrt{-1}\partial\bar{\partial}\bigl(((f+\varepsilon)\theta)^{n-1}\bigr)
 =\frac1n\Delta_\theta\bigl((f+\varepsilon)^{n-1}\bigr)\theta^n,
\]
where $\Delta_\theta u=\tr_\theta(\sqrt{-1}\partial\bar{\partial}u)$.
Suppose for contradiction that the initial metric is Gauduchon. The
maximum principle on compact $X$ makes $(f+\varepsilon)^{n-1}$ constant.
Then $f$ is constant, which contradicts $\varnothing\ne f^{-1}(0)=E\subsetneq X$.
In dimension two, this identifies the hypothesis separating our examples
from the theorem of Gill and Smith~\cite[Theorem~1.2]{GillSmith}.

\begin{remark}\label{rem:plane-case}
For $X=\PP^2$, the set $E$ in Theorem~\ref{thm:A} can be chosen explicitly as
\begin{equation}\label{eq:Z}
 E=Z=\bigl\{[z_0:z_1:z_2]\in\PP^2:
       \max_j|z_j|\text{ is attained at least twice}\bigr\}.
\end{equation}
\end{remark}

We next study how much $\Sigma'$ can vary while the complex manifold,
the singular set $\Sigma$, and the volume form at every time remain
fixed.

Let
\[
 A=E_{\sqrt{-1}}\times E_{\sqrt{-1}\sqrt2},\qquad
 E_\tau=\CC/(\ZZ+\tau\ZZ)\quad(\operatorname{Im}\tau>0),
 \qquad M=\PP^1\times A.
\]
For $p\in A$, put $F_p=\PP^1\times\{p\}$. Define
\[
 y_A([z_1],[z_2])=\operatorname{Re}(z_1+z_2)\bmod\ZZ,\qquad
 y=y_A\circ\pr_A:M\longrightarrow S^1=\RR/\ZZ,
\]
where $\pr_A:M\to A$ is the projection.

Fix a nonempty proper closed set $K\subset S^1$ and put $B_K=y_A^{-1}(K)$.
Choose a smooth $u_K\ge0$ on $S^1$ with zero set $K$, and set
$f=u_K^4$, $h=(1+f)^{-1}$. On $\PP^1$ fix a nonconstant smooth real
function $\varphi$ and the Fubini--Study form $\sigma=2\omegaFS$
normalized by $\int_{\PP^1}\sigma=4\pi$.
Write $dz_1,dz_2$ for the differentials induced by the standard coordinates
on the universal cover $\CC^2$ of $A$. On $M$ we pull back $f,h$ by $y$
and forms and functions on $\PP^1$ and $A$ by the respective projections.

For $L>0$ and $\gamma\in C^\infty(A,\RR)$, define the Hermitian metric
\begin{equation}\label{eq:Binitial}
 \begin{aligned}
 \theta_\gamma&=dz_1+\gamma\,\partial\varphi,\qquad \nu=dz_1+dz_2,\\
 \omega_{\gamma,0}&=(1+f)\sigma
   +\sqrt{-1}\,h\,\theta_\gamma\wedge\bar\theta_\gamma
   +\sqrt{-1}\,L\,\nu\wedge\bar\nu .
 \end{aligned}
\end{equation}
Let $\omega_\gamma(t)$ denote the solution of \eqref{eq:CR} with
$\omega_\gamma(0)=\omega_{\gamma,0}$. Write $V_*$ for
$\lim_{t\uparrow1}\frac{1}{3!}\int_M\omega_\gamma(t)^3$ when this limit
exists and is independent of $\gamma$.

\Needspace{10\baselineskip}
\begin{mainthm}\label{thm:B}
There exists $L_0=L_0(u_K)>0$ such that, for each fixed $L\ge L_0$
and every $\gamma\in C^\infty(A,\RR)$, the flow $\omega_\gamma(t)$ satisfies
\[
 T=1,\qquad \Sigma=\PP^1\times B_K,\qquad
 \Sigma'_\gamma=\PP^1\times\bigl(B_K\cap\gamma^{-1}(0)\bigr).
\]
The set $\Sigma$ is nonanalytic. The volume form $\omega_\gamma(t)^3/3!$
is independent of $\gamma$ for each $0\le t<1$. The common limiting
total volume satisfies $0<V_*<\infty$.

The initial metric \eqref{eq:Binitial} is Gauduchon if and only if
$\gamma=c\circ y_A$ for some $c\in C^\infty(S^1,\RR)$.
As $c$ varies, the collapsing loci are precisely the sets $y^{-1}(H)$
with $H\subseteq K$ closed.
\end{mainthm}

Given a closed set $P\subseteq B_K$, choose a smooth real function
$\gamma$ on $A$ with zero set $P$. Then $F_p$ collapses exactly when
$p\in P$. By
\eqref{eq:chern-ricci}, the Chern--Ricci form is also independent of
$\gamma$ at each time.
Taking $P=\{p\}$ makes a single fiber collapse. If $\omega_{\gamma,0}$
is Gauduchon and $F_p$ collapses, so does every
$F_q$ with $y_A(q)=y_A(p)$. Taking $H=\varnothing$ gives a
Gauduchon threefold with a nonanalytic singular set and no
collapsing subvariety. Thus the conclusion of Gill and
Smith~\cite[Theorem~1.2]{GillSmith} for Gauduchon surfaces
does not extend to dimension three.

In complex dimension at least two, Gauduchon~\cite{Gauduchon} proved
the existence and uniqueness up to scale of a Gauduchon representative
in a Hermitian conformal class. Sz\'ekelyhidi, Tosatti and Weinkove~\cite{STWGauduchon}
constructed Gauduchon metrics with prescribed volume form up to a
positive constant and fixed Aeppli class of $\omega^{n-1}$.
Theorem~\ref{thm:B} describes how the Gauduchon condition on
$\omega_{\gamma,0}$ restricts the set of collapsing fibers.

\begin{remark}\label{rem:second}
In a forthcoming paper we study how fiber periods and contraction
directions affect which subvarieties collapse under the Chern--Ricci
flow on holomorphic torus bundles.
\end{remark}

This paper is arranged as follows. Section~\ref{sec:preliminaries}
fixes the curvature conventions and recalls the scalar equation,
the maximal-time criterion and pairing with currents.
Sections~\ref{sec:fano} and~\ref{sec:threefold} prove
Theorems~\ref{thm:A} and~\ref{thm:B}, respectively.

\section{Preliminaries}\label{sec:preliminaries}

For a closed form $\eta$, $[\eta]_{\mathrm{dR}}$ denotes its de Rham
cohomology class. We write $U\Subset V$ when the closure of $U$ is
a compact subset of the open set $V$.

\subsection{Curvature conventions}
Let $X$ be a compact complex manifold of dimension $n$. In local
holomorphic coordinates, a Hermitian metric is written as
\[
 \begin{gathered}
 \omega=\sqrt{-1}\,g_{j\bar k}\,dz^j\wedge d\bar z^k,\qquad
 \Delta_\omega u=g^{j\bar k}\partial_j\partial_{\bar k}u.
 \end{gathered}
\]
The Chern connection on $T^{1,0}X$ preserves the Hermitian metric and
has $(0,1)$-part $\bar{\partial}$. Its coefficients and curvature are
\[
 \Gamma^p_{jk}=g^{p\bar q}\partial_jg_{k\bar q},\qquad
 R_{j\bar\ell k}{}^p=-\partial_{\bar\ell}\Gamma^p_{jk}.
\]
Write $\RmCh$ for the full Chern curvature tensor. The first
Chern--Ricci form \eqref{eq:chern-ricci} satisfies
\begin{equation}\label{eq:ricci-convention}
 \begin{gathered}
 \Ric(\omega)=\sqrt{-1}\,R_{j\bar\ell k}{}^k\,dz^j\wedge d\bar z^\ell,\\
 |\Ric(\omega)|_\omega\le\sqrt n\,|\RmCh(\omega)|_\omega.
 \end{gathered}
\end{equation}
For a real $(1,1)$-form
$\eta=\sqrt{-1}\,\eta_{j\bar k}\,dz^j\wedge d\bar z^k$, set
\[
 \eta(v,\bar v)=\eta_{j\bar k}v^j\bar v^k,\qquad
 \tr_\omega\eta=g^{j\bar k}\eta_{j\bar k}.
\]

The K\"ahler and Gauduchon conditions are, respectively,
\[
 d\omega=0,\qquad \sqrt{-1}\partial\bar{\partial}\omega^{n-1}=0.
\]

\subsection{The scalar equation and maximal time}
The volume form of a Hermitian metric is $dV_\omega=\omega^n/n!$.
For the scalar equation, fix a smooth positive reference form $\Omega$.
In holomorphic coordinates write
$\Omega=\rho\bigwedge_{j=1}^n(\sqrt{-1}\,dz^j\wedge d\bar z^j)$.
Set
\begin{equation}\label{eq:volume-ricci}
 \Ric(\Omega)=-\sqrt{-1}\partial\bar{\partial}\log\rho,\qquad
 \alpha_t=\omega_0-t\Ric(\Omega).
\end{equation}

Tosatti and Weinkove~\cite[\S4, equation~(4.1)]{TosattiWeinkoveEvolution} reduce
\eqref{eq:CR} to the scalar equation
\begin{equation}\label{eq:reference}
 \begin{gathered}
 \omega(t)=\alpha_t+\sqrt{-1}\partial\bar{\partial}\varphi(t)>0,\\
 \partial_t\varphi=\log\frac{(\alpha_t+\sqrt{-1}\partial\bar{\partial}\varphi)^n}{\Omega},
 \qquad \varphi(0)=0.
 \end{gathered}
\end{equation}
The parabolic maximum principle gives uniqueness.

By Tosatti and Weinkove~\cite[Theorem~1.2]{TosattiWeinkoveEvolution},
the maximal existence time is
\begin{equation}\label{eq:maximal-time}
 T=\sup\bigl\{t\ge0:\alpha_t+\sqrt{-1}\partial\bar{\partial} u>0
          \text{ for some }u\in C^\infty(X,\RR)\bigr\}.
\end{equation}
The standard choice in \eqref{eq:reference} is
$\Omega=\omega_0^n=n!\,dV_{\omega_0}$. The criterion \eqref{eq:maximal-time}
is independent of this choice since
\[
 \Ric(\omega_0)-\Ric(\Omega)=-\sqrt{-1}\partial\bar{\partial}\log(\omega_0^n/\Omega).
\]

\subsection{Singular sets and subvariety volumes}
For a solution of \eqref{eq:CR} with finite maximal time $T$,
the singular set is
\begin{equation}\label{eq:singular-set}
 \Sigma=\bigl\{x\in X:
   \limsup_{t\uparrow T}\sup_U|\RmCh(\omega(t))|_{\omega(t)}=\infty
   \text{ for every neighborhood }U\ni x\bigr\}.
\end{equation}
If $V\subseteq X$ is a compact irreducible analytic subvariety of
complex dimension $p>0$, let $V_{\reg}$ denote its regular locus and put
\begin{equation}\label{eq:loci}
 \Vol_t(V)=\frac1{p!}\int_{V_{\reg}}\omega(t)^p,\qquad
 \Sigma'=\bigcup_{\lim_{t\uparrow T}\Vol_t(V)=0}V.
\end{equation}
The choice $V=X$ is allowed. Tosatti and
Weinkove~\cite[\S6, equation~(6.1)]{TosattiWeinkoveSurvey} record
the general inclusion
\begin{equation}\label{eq:general-inclusion}
 \Sigma'\subseteq\Sigma.
\end{equation}

Let $\iota:V_{\reg}\hookrightarrow X$ be the inclusion. The integration
current $[V]$ of bidimension $(p,p)$ acts on a smooth compactly
supported $(p,p)$-form $\eta$ by
\[
 \langle[V],\eta\rangle=\int_{V_{\reg}}\iota^*\eta
\]
with the complex orientation on $V_{\reg}$.
By Demailly~\cite[Chapter~III, \S2.B, Lemma~(2.6) and
Theorem~(2.7)]{DemaillyBook}, $[V]$ is positive and closed and has
locally finite mass. Thus for any smooth Hermitian metric $\omega_*$ on compact $X$,
$\int_{V_{\reg}}\omega_*^p<\infty$.

Suppose that $\omega(t)$ converges uniformly to a continuous
semipositive form $\omega_T$. There are $t_0<T$ and $C_*>0$,
depending on this family and $\omega_*$, such that
\[
 0\le\omega(t)^p|_{V_{\reg}}\le C_*^p\omega_*^p|_{V_{\reg}}
 \qquad(t_0\le t<T).
\]
The dominated convergence theorem therefore gives
\begin{equation}\label{eq:terminal-volume}
 \lim_{t\uparrow T}\Vol_t(V)=\frac1{p!}\int_{V_{\reg}}\omega_T^p.
\end{equation}

\subsection{Pairing with currents}
A real current $Q$ of bidimension $(1,1)$ acts on smooth real
$(1,1)$-forms. It is positive when $Q(\eta)\ge0$ for every
semipositive $(1,1)$-form $\eta$.

If $\sqrt{-1}\partial\bar{\partial}Q=0$, the definition of the
distributional derivatives gives, for $u\in C^\infty(X,\RR)$,
\[
 Q(\sqrt{-1}\partial\bar{\partial}u)
 =\langle\sqrt{-1}\partial\bar{\partial}Q,u\rangle=0.
\]
Applying $Q$ to \eqref{eq:reference} and using \eqref{eq:volume-ricci} gives
\begin{equation}\label{eq:current-pairing}
 Q(\omega(t))=Q(\alpha_t)=Q(\omega_0)-tQ(\Ric(\Omega)).
\end{equation}
Every compact irreducible analytic curve $C$ defines a positive
$d$-closed current $[C]$ of bidimension $(1,1)$. Formula
\eqref{eq:current-pairing} applies both to $[C]$ and to the positive
closed current of Lemma~\ref{lem:plane-current}, whose support
contains no compact curve.

\subsection{Smooth zero sets}\label{subsec:zero-sets}
Every closed subset $P$ of a compact smooth manifold $Y$ is the zero
set of a smooth nonnegative function $u_P$. Choose nonnegative smooth
bump functions $\rho_j$ supported in $Y\setminus P$, and rescale them so that
\[
 Y\setminus P=\bigcup_{j\ge1}\{\rho_j>0\},\qquad
 \|\rho_j\|_{C^j(Y)}\le2^{-j}.
\]
Then
\[
 \begin{gathered}
 u_P:=\sum_{j\ge1}\rho_j\ge0,\qquad u_P^{-1}(0)=P,\\
 \sum_{j\ge m}\|\rho_j\|_{C^m(Y)}
 \le\sum_{j\ge m}2^{-j}<\infty\quad(m\ge1).
 \end{gathered}
\]
Thus $u_P\in C^\infty(Y)$. Take $u_\varnothing=1$.

\subsection{A local estimate for the logarithm of the determinant}
\label{subsec:matrix-estimate}
Write $Q_\rho=B_\rho(0)\times(-\rho^2,0]$ in real dimension $2n$.
In coordinates $z_j=x_j+\sqrt{-1}\,y_j$, let $P$ be the real-linear map
from symmetric to Hermitian matrices given by $P(D^2u)=(\partial_j\partial_{\bar k}u)$.

\begin{lemma}\label{lem:local-determinant}
Let $G$ be a $C^1$ Hermitian matrix field on $\overline Q_1$ with
$0<aI\le G\le bI$ and $\|G\|_{C^1}\le K$. There exists
$\mu=\mu(n,a,b,K)>0$ with the following property. Suppose
$u\in C^{2,1}(\overline Q_1,\RR)$ satisfies
\[
 \partial_t u=\log\frac{\det(G+P(D^2u))}{\det G}\ \text{in }Q_1,\qquad
 G+P(D^2u)>0\ \text{on }\overline Q_1 .
\]
If $\|u\|_{L^\infty(Q_1)}\le\mu$, then
\begin{equation}\label{eq:local-determinant}
 \tfrac a2 I\le G+P(D^2u)\le 2bI\qquad\text{on }Q_{1/2}.
\end{equation}
\end{lemma}

\begin{proof}
Put $F(M,x,t)=\log\det(G+P(M))-\log\det G$. Choose
$\delta=\delta(n,a,b)>0$ so that $aI/2\le G+P(M)\le2bI$ for
$\|M\|\le2\delta$ in operator norm. For $N\ge0$, the complex Hessian
of $\tfrac12 x^{\mathsf T}Nx$ gives $P(N)\ge0$ and $\tr P(N)=\tfrac14\tr N$. Thus
\[
 \frac{\tr N}{8b}\le
 D_MF[N]=\tr\bigl((G+P(M))^{-1}P(N)\bigr)
 \le\frac{\tr N}{2a}.
\]
On this ball $F(0,x,t)=0$, and the $C^1$ norm of $F$ and the Lipschitz
constant of $D_MF$ in $M$ are bounded in terms of $n,a,b,K$.

Choose $0<\eta<\min\{a/2,\min_{\overline Q_1}\lambda_{\min}(G+P(D^2u))\}$.
Extend $\log|_{[\eta,\infty)}$ to a smooth nondecreasing function $\ell_\eta$
on $\RR$. By eigenvalue monotonicity the operator
\[
 F_\eta(M,x,t)=\tr\ell_\eta(G+P(M))-\tr\ell_\eta(G)
\]
is nondecreasing in $M$. It equals $F$ along $u$ and for $\|M\|\le2\delta$,
so the local bounds are independent of $\eta$.
Wang~\cite[Theorem~1.1]{Wang}, applied at the zero solution with exponent
$1/2$, gives $\|D^2u\|_{L^\infty(Q_{1/2})}\le\delta$ for
$\|u\|_{L^\infty(Q_1)}\le\mu(n,a,b,K)$. This proves \eqref{eq:local-determinant}.
\end{proof}

\section{Finite-time singularities on Fano manifolds}\label{sec:fano}

\subsection{A positive current on \texorpdfstring{$\PP^2$}{the projective plane}}
Let $Z$ be the set in \eqref{eq:Z}. The hyperplane line bundle
$\mathcal O_{\PP^2}(1)$ is the dual of the tautological line bundle
$\mathcal O_{\PP^2}(-1)$. Normalize the Fubini--Study form by
$[\omegaFS]_{\mathrm{dR}}=2\pi c_1(\mathcal O_{\PP^2}(1))$ and put
$\omegaKE=3\omegaFS$, so that $\Ric(\omegaKE)=\omegaKE$.

We use the following consequence of Demailly's construction.

\begin{lemma}\label{lem:plane-current}
There is a positive closed current $\Dcur$ of bidimension $(1,1)$ with
$\Dcur(\omegaKE)=1$ and $\supp\Dcur=Z$.
The set $Z$ contains no compact irreducible curve.
\end{lemma}

\begin{proof}
For the Fermat curves $\Gamma_d=\{z_0^d+z_1^d+z_2^d=0\}\subset\PP^2$,
Demailly~\cite[Theorem~1.6]{Demailly} proves that the normalized integration
currents satisfy $d^{-1}[\Gamma_d]\rightharpoonup\Dcur_0$ as $d\to\infty$,
where $\Dcur_0$ is an extremal positive closed current of bidimension $(1,1)$.
This weak convergence means that $d^{-1}\int_{\Gamma_d}\eta\to\langle\Dcur_0,\eta\rangle$
for every smooth $(1,1)$-form $\eta$ on $\PP^2$.
In the disk formula \cite[pp.~355--357]{Demailly}, Lebesgue measure has full
support on each parameter circle. Thus $\supp\Dcur_0$ is the closure of
the three open faces foliated by these disks, namely $Z$.

Since $\omegaKE$ is positive definite, $m:=\Dcur_0(\omegaKE)>0$.
Set $\Dcur=m^{-1}\Dcur_0$. Then
\[
 \Dcur(\omegaKE)=\frac{\Dcur_0(\omegaKE)}{m}=1,\qquad
 \supp\Dcur=\supp\Dcur_0=Z.
\]

Suppose for contradiction that $Z$ contains a compact irreducible curve $C$.
By \cite[Theorem~3.5]{Demailly}, its integration current satisfies
$[C]=a\Dcur$ for some $a>0$. Hence
\[
 C=\supp[C]=\supp\Dcur=Z,
\]
which contradicts $\dim_{\RR}C=2$, since $Z$ contains a real three-dimensional face.
\end{proof}

\subsection{Lifetime and local curvature}
Let $(X,\theta)$ be compact K\"ahler of dimension $n$, with
$[\theta]_{\mathrm{dR}}=2\pi c_1(X)$. By the $\partial\bar{\partial}$-lemma
(see, e.g., Demailly~\cite[Chapter~VI, Lemma~(8.6)]{DemaillyBook}), choose
$u\in C^\infty(X,\RR)$ with
\[
 \Ric(\theta^n)-\theta=\sqrt{-1}\partial\bar{\partial}u,\qquad
 \Omega=e^u\theta^n,\qquad \Ric(\Omega)=\theta.
\]
Fix a smooth $f\ge0$ with nonempty zero set $E$ and a positive closed
current $Q$ of bidimension $(1,1)$ with $\supp Q=E$ and $Q(\theta)=1$.
Let $\omega_\varepsilon(t)$ solve \eqref{eq:CR} with Hermitian initial
metric $\omega_{\varepsilon,0}=(f+\varepsilon)\theta$.

\begin{proposition}\label{prop:lifespan}
For every $\varepsilon>0$, the maximal time is $T_\varepsilon=\varepsilon$.
Every compact irreducible curve $C$ satisfies
\[
 \lim_{t\uparrow\varepsilon}\Vol_t(C)=\int_C f\theta .
\]
Let $\lambda_{\max}(x,t)$ denote the largest eigenvalue of the Hermitian
endomorphism $\omega_\varepsilon(t)^{-1}\Ric(\omega_\varepsilon(t))$
of $T_x^{1,0}X$. For every open set $U$ with $U\cap E\ne\varnothing$,
\begin{equation}\label{eq:blowup}
 \limsup_{t\uparrow\varepsilon}(\varepsilon-t)
     \sup_{x\in U}\lambda_{\max}(x,t)\ge1.
\end{equation}
\end{proposition}

\begin{proof}
For $t<\varepsilon$, $\alpha_t=(f+\varepsilon-t)\theta>0$,
so \eqref{eq:maximal-time} gives $T_\varepsilon\ge\varepsilon$. By
\eqref{eq:reference},
\begin{equation}\label{eq:scalar}
 \omega_\varepsilon=\alpha_t+\sqrt{-1}\partial\bar{\partial}\varphi,\qquad
 \partial_t\varphi=\log(\omega_\varepsilon^n/\Omega),\qquad \varphi(0)=0.
\end{equation}
The measure $g\mapsto Q(g\theta)$ is supported on $E=f^{-1}(0)$,
so $Q(f\theta)=0$. Pairing with $Q$ and $[C]$ by
\eqref{eq:current-pairing} gives
\begin{equation}\label{eq:pairings}
 \begin{aligned}
 Q(\omega_\varepsilon(t))&=Q(f\theta)+(\varepsilon-t)Q(\theta)=\varepsilon-t,\\
 \Vol_t(C)&=\int_C(f+\varepsilon-t)\theta.
 \end{aligned}
\end{equation}
Since $Q$ is nonzero and positive, the first pairing is positive for every
$t<T_\varepsilon$. Thus $T_\varepsilon=\varepsilon$. The second identity
gives the limit of $\Vol_t(C)$.

Since $U\cap\supp Q\ne\varnothing$, choose $0\le h\le1$ in $C_c^\infty(U)$
with $Q(h\theta)>0$. For $m(t)=Q(h\omega_\varepsilon(t))$ and
$\Lambda_U(t)=\sup_{x\in U}\lambda_{\max}(x,t)$, \eqref{eq:pairings} and the flow give
\[
 \begin{aligned}
  0<m(t)&\le Q(\omega_\varepsilon(t))=\varepsilon-t,\\
  m'(t)&=-Q(h\Ric(\omega_\varepsilon(t)))\ge-\Lambda_U(t)m(t).
 \end{aligned}
\]
Suppose for contradiction that \eqref{eq:blowup} fails. Then
$\Lambda_U(t)\le b/(\varepsilon-t)$ for some $b<1$ and all
$t_0\le t<\varepsilon$. Integrating $m'/m\ge-b/(\varepsilon-t)$ yields
\[
 m(t)\ge m(t_0)
   \left(\frac{\varepsilon-t}{\varepsilon-t_0}\right)^b,
\]
which contradicts $m(t)\le\varepsilon-t$ as $t\uparrow\varepsilon$.
\end{proof}

For $0<\varepsilon\le1$, set $B=\|\log(\theta^n/\Omega)\|_\infty$ and
$A=B+n\log(1+\max_X f)$. Set
\[
 \ell(t)=n\int_0^t\log(\varepsilon-s)\,ds-Bt,\qquad a(t)=At .
\]
Then $\ell(0)=a(0)=0$ and
\[
 \ell'(t)\le n\log(f+\varepsilon-t)+\log(\theta^n/\Omega)
          =\log(\alpha_t^n/\Omega)\le a'(t).
\]
Parabolic comparison in \eqref{eq:scalar} gives $\ell\le\varphi\le a$
on each $[0,t_0]$, $t_0<\varepsilon$, as in Tosatti and
Weinkove~\cite[proof of Proposition~5.1(i)]{TosattiWeinkoveEvolution}.
Since $\int_0^\varepsilon|\log s|\,ds=\varepsilon(1-\log\varepsilon)$,
\begin{equation}\label{eq:C0}
 \sup_{0\le t<\varepsilon}\|\varphi(t)\|_{L^\infty(X)}
 \le(n+A)\varepsilon(1+|\log\varepsilon|).
\end{equation}

\begin{proposition}\label{prop:local}
Each compact $L\subset X\setminus E$ has a neighborhood $V$ and
constants $C_L>1$, $\varepsilon_L>0$, depending on $L,f,\theta,\Omega$,
such that on $V\times[0,\varepsilon)$, for $0<\varepsilon<\varepsilon_L$,
\begin{equation}\label{eq:fano-local}
 C_L^{-1}\theta\le\omega_\varepsilon(t)\le C_L\theta,\qquad
 |\RmCh(\omega_\varepsilon(t))|_{\omega_\varepsilon(t)}\le C_L.
\end{equation}
\end{proposition}

\begin{proof}
Choose $L\subset U\Subset X\setminus E$, with $U$ open, and a smooth
$\widetilde f>0$ on $X$ equal to $f$ on $U$. Let
$\widetilde\omega_\varepsilon(t)$ solve \eqref{eq:CR} with initial metric
$(\widetilde f+\varepsilon)\theta$. Its potential in \eqref{eq:reference}
satisfies
\[
 \begin{aligned}
 \widetilde\omega_\varepsilon
  &=(\widetilde f+\varepsilon-t)\theta+
     \sqrt{-1}\partial\bar{\partial}\widetilde\varphi_\varepsilon,\\
 \partial_t\widetilde\varphi_\varepsilon
  &=\log(\widetilde\omega_\varepsilon^n/\Omega),\qquad
    \widetilde\varphi_\varepsilon(0)=0.
 \end{aligned}
\]
The initial metrics $(\widetilde f+\varepsilon)\theta$, $0\le\varepsilon\le1$,
form a smooth family of positive metrics. Short-time existence
(Tosatti and Weinkove~\cite[\S4]{TosattiWeinkoveEvolution}) and smooth
dependence give uniform smooth bounds for $\widetilde\omega_\varepsilon$
and uniform equivalence to $\theta$ on a common $[0,\tau]$.

Set $v_\varepsilon=\varphi-\widetilde\varphi_\varepsilon$. On $U$ we have
$\widetilde f=f$, so both metric formulas have reference form $(f+\varepsilon-t)\theta$ and
$\omega_\varepsilon-\widetilde\omega_\varepsilon
=\sqrt{-1}\partial\bar{\partial}v_\varepsilon$.
In local holomorphic coordinates let $G$ be the matrix of
$\widetilde\omega_\varepsilon$. Then $G+P(D^2v_\varepsilon)$ is the matrix of
$\omega_\varepsilon$, where $P(D^2v_\varepsilon)
=(\partial_j\partial_{\bar k}v_\varepsilon)$. Subtracting the scalar equations gives
\begin{equation}\label{eq:difference}
 \partial_t v_\varepsilon
   =\log\frac{\det(G+P(D^2v_\varepsilon))}{\det G},\qquad
 \|v_\varepsilon\|_{L^\infty(U\times[0,\varepsilon))}
   \le C_U\varepsilon(1+|\log\varepsilon|).
\end{equation}
For $0<\varepsilon<\min\{1,\tau\}$, the bound follows from \eqref{eq:C0} and
$|\widetilde\varphi_\varepsilon(t)|\le
t\sup_{X\times[0,\tau]}|\partial_t\widetilde\varphi_\varepsilon|$.
Here $C_U$ depends only on $f,\widetilde f,\theta,\Omega$.

To use a backward cylinder even when its lower end precedes $t=0$, set for $t<0$
\[
 G(x,t)=G(x,0)+t\,\partial_tG(x,0),\qquad v_\varepsilon(x,t)=0 .
\]
Since $v_\varepsilon(\cdot,0)\equiv0$, \eqref{eq:difference} gives
$\partial_t v_\varepsilon(\cdot,0)=0$. Thus the extended $v_\varepsilon$
is a $C^{2,1}$ solution of the determinant equation across $t=0$.
On a relatively compact subchart of a coordinate chart in $U$, the smooth bounds give
$a,b,K,\delta_0>0$, independent of $\varepsilon$, such that
\[
 aI\le G\le bI,\qquad \|G\|_{C^1}\le K\qquad(-\delta_0\le t\le\tau).
\]

Fix a coordinate ball $B_r(x_0)$ with closure in this subchart,
$r<1$ and $r^2<\delta_0$.
For $0\le t_*<\varepsilon$ and $(x,s)\in Q_1=B_1(0)\times(-1,0]$, set
$(y,t)=(x_0+rx,t_*+r^2s)$ and
\[
 v_{\varepsilon,r}(x,s)=r^{-2}v_\varepsilon(y,t),\qquad G_r(x,s)=G(y,t).
\]
Since $D_x^2v_{\varepsilon,r}=D_y^2v_\varepsilon$ and
$\partial_s v_{\varepsilon,r}=\partial_t v_\varepsilon$, the rescaled
function satisfies the same equation with coefficient $G_r$.
Let $\mu=\mu(n,a,b,K)$ be the threshold in Lemma~\ref{lem:local-determinant}.
By \eqref{eq:difference}, for all sufficiently small $\varepsilon$,
\[
 \|v_{\varepsilon,r}\|_{L^\infty(Q_1)}
 \le C_U r^{-2}\varepsilon(1+|\log\varepsilon|)\le\mu .
\]
At $s=0$, \eqref{eq:local-determinant} bounds the matrix of
$\omega_\varepsilon(t_*)$ between $aI/2$ and $2bI$ on $B_{r/2}(x_0)$.
Since $\inf_{B_r(x_0)} f>0$ and $\omega_{\varepsilon,0}=(f+\varepsilon)\theta$, this gives
\[
 N^{-1}\omega_{\varepsilon,0}\le\omega_\varepsilon(t_*)\le N\omega_{\varepsilon,0}
 \quad\text{on } B_{r/2}(x_0)
\]
with $N$ depending only on the coordinate ball and the fixed data.
The initial metrics have uniform bounds on torsion through three covariant
derivatives and curvature through one.
Sherman and Weinkove~\cite[Theorem~1.1(ii) and Remarks~3.1, 4.1]{ShermanWeinkove}
therefore give
\[
 \sup_{B_{r/8}(x_0)\times[0,\varepsilon)}
 |\RmCh(\omega_\varepsilon)|_{\omega_\varepsilon}\le C_{x_0,r} .
\]
Here $C_{x_0,r}$ is independent of $\varepsilon$. A finite union of the
inner balls $B_{r/8}(x_0)$ covering $L$ gives $V$ in \eqref{eq:fano-local}.
\end{proof}

\subsection{Terminal volumes}
\begin{lemma}\label{lem:fano-volume}
For each $0<\varepsilon\le1$ and each compact irreducible analytic
subvariety $W\subseteq X$ of dimension $p>0$,
$\lim_{t\uparrow\varepsilon}\Vol_t(W)$ exists and is finite.
\end{lemma}

\begin{proof}
Differentiating \eqref{eq:scalar} gives
\[
 (\partial_t-\Delta_{\omega_\varepsilon})\partial_t\varphi
 =-\tr_{\omega_\varepsilon}\theta,\qquad \partial_t\varphi(\cdot,0)\le A .
\]
The maximum principle gives $\partial_t\varphi\le A$. By \eqref{eq:C0},
$\varphi(x,t)-At$ decreases to a bounded limit $\psi_\varepsilon(x)$
at every $x\in X$ as $t\uparrow\varepsilon$.

Set $C_0=2+\max_X f$ and decompose
\[
 T_t=C_0\theta+\sqrt{-1}\partial\bar{\partial}\varphi(t),\qquad
 \beta_t=(f+\varepsilon-t-C_0)\theta,\qquad \omega_\varepsilon(t)=T_t+\beta_t .
\]
Since $C_0-f-\varepsilon+t\ge1$, $T_t=\omega_\varepsilon(t)+(C_0-f-\varepsilon+t)\theta>0$.
Locally write $C_0\theta=\sqrt{-1}\partial\bar{\partial}\rho$. The potentials $u_t(x)$ satisfy
\[
 u_t=\rho+\varphi(t)-At,\qquad
 \sqrt{-1}\partial\bar{\partial}u_t=T_t,\qquad
 u_t(x)\downarrow u_*(x):=\rho(x)+\psi_\varepsilon(x)
 \quad(t\uparrow\varepsilon).
\]

For each $t_j\uparrow\varepsilon$, the Bedford--Taylor monotone convergence
theorem~\cite[Theorem~2.1]{BedfordTaylor}, applied with the integration current
$[W]$ (see, e.g., Demailly~\cite[Chapter~III, Theorem~(3.7)(b)]{DemaillyBook}),
gives the local weak limit
\[
 \lim_{j\to\infty}T_{t_j}^k\wedge[W]
   =(\sqrt{-1}\partial\bar{\partial}u_*)^k\wedge[W],\qquad 0\le k\le p .
\]
Here $u_*$ is locally bounded and plurisubharmonic. By Stokes' theorem
and the definition of $\beta_t$,
\[
 \int_W T_t^k\wedge\theta^{p-k}=C_0^k\int_W\theta^p,\qquad
 \beta_t\longrightarrow(f-C_0)\theta\quad\text{in }C^\infty(X).
\]
Hence each term has a finite, sequence-independent limit in
\[
 p!\,\Vol_t(W)=\sum_{k=0}^p\binom pk
 \big\langle T_t^k\wedge[W],\beta_t^{p-k}\big\rangle .
\]
\end{proof}

For $(X,\theta,\Omega,E,Q)=(\PP^2,\omegaKE,\omegaKE^2,Z,\Dcur)$,
expanding \eqref{eq:scalar} and integrating by parts gives
\begin{equation}\label{eq:volume}
 2\Vol_t(X)=\int_X(f+\varepsilon-t)^2\omegaKE^2
   +2\int_X\varphi(t)\sqrt{-1}\partial\bar{\partial}(f\omegaKE).
\end{equation}
By \eqref{eq:C0}, the second term has absolute value at most
$C_f\varepsilon(1+|\log\varepsilon|)$, where
$C_f=2(2+A)\int_X|\sqrt{-1}\partial\bar{\partial}(f\omegaKE)|$.
Together with Lemma~\ref{lem:fano-volume}, this gives
\begin{equation}\label{eq:volume-limit}
 2\lim_{t\uparrow\varepsilon}\Vol_t(X)
 =\int_X f^2\omegaKE^2+O_f\bigl(\varepsilon(1+|\log\varepsilon|)\bigr)>0
 \quad(0<\varepsilon\ll1).
\end{equation}
Here the implicit constant in $O_f$ is bounded by $C_f$, independently of $\varepsilon$.
Every curve $C$ has limiting area $\int_C f\omegaKE>0$ by
\eqref{eq:pairings} and Lemma~\ref{lem:plane-current}. Hence
$\Sigma'_\varepsilon=\varnothing$. By \eqref{eq:blowup} and
\eqref{eq:fano-local}, $Z\subseteq\Sigma_\varepsilon\subsetneq\PP^2$.
The real hypersurface patch in $Z$ rules out analyticity.

\subsection{The Fano construction}
\begin{lemma}\label{lem:fano-geometry}
Every smooth Fano manifold $X$ of dimension $n\ge2$ contains a smooth
irreducible projective surface $S$ and compact sets $E\subset S$, $D\subset X\setminus E$
such that:
\begin{enumerate}
\item $E$ contains a real hypersurface patch of $S$ but no compact curve;
\item $D\cap W\ne\varnothing$ for every irreducible analytic subvariety
$W\subseteq X$ with $\dim_\CC W\ge2$;
\item for every K\"ahler form $\theta$ on $X$, there is a positive closed
current $Q$ of bidimension $(1,1)$ with $\supp Q=E$ and $Q(\theta)=1$.
\end{enumerate}
\end{lemma}

\begin{proof}
Embed $X$ in $\PP^N$. By Bertini's theorem (see, e.g.,
Hartshorne~\cite[Chapter~II, Theorem~8.18]{Hartshorne}), $n-2$ general
hyperplane sections give a smooth irreducible surface $S$ for $n>2$.
For $n=2$ take $S=X$. Three general linear forms without a common zero
on $S$ give
\[
 \pi=[\ell_0:\ell_1:\ell_2]:S\to\PP^2,\qquad
 \deg_C\pi^*\mathcal O(1)=\deg_C\mathcal O_S(1)>0
\]
for every irreducible curve $C\subset S$. Hence $\pi$ contracts no curve
and is finite and surjective. Set
\begin{equation}\label{eq:fano-ED}
 E=\pi^{-1}(Z),\qquad D=X\cap\{\ell_1=\ell_2=0\}.
\end{equation}
Here $Z$ is defined by \eqref{eq:Z}.
Since $[1:0:0]\notin Z$, the set $D\cap S=\pi^{-1}([1:0:0])$ is
nonempty and $D\cap E=\varnothing$. A compact curve in $S$ has a curve
as its finite image, so Lemma~\ref{lem:plane-current} excludes compact curves in $E$.

On $U_k=\{z_k\ne0\}$ put $u_k=\log\max_j|z_j/z_k|$. These continuous
plurisubharmonic functions differ by pluriharmonic functions on overlaps.
Their complex Hessians vanish off $Z$ and are nonzero along the open
faces, where the maximum changes between two logarithms. By
Demailly~\cite[Theorem~3.5]{Demailly}, the normalized current $\Dcur$
of Lemma~\ref{lem:plane-current} satisfies
\[
 \Dcur|_{U_k}=c\sqrt{-1}\partial\bar{\partial}u_k,\qquad
 (\pi^*\Dcur)|_{\pi^{-1}(U_k)}
   =c\sqrt{-1}\partial\bar{\partial}(u_k\circ\pi),
\]
where $c>0$ is fixed by $\Dcur(\omegaKE)=1$.
Let $Z^\circ$ be the union of the three open faces of $Z$ away from the
branch locus. The branch locus has real dimension at most two and $\pi$ is open, so
\[
 \overline{Z^\circ}=Z,\qquad \overline{\pi^{-1}(Z^\circ)}=E .
\]
On $\pi^{-1}(Z^\circ)$ the map is locally biholomorphic. Thus $E$
contains a real hypersurface patch, and
$\pi^{-1}(Z^\circ)\subset\supp(\pi^*\Dcur)\subset E$.
For the inclusion $i:S\hookrightarrow X$,
\[
 Q=\frac{i_*\pi^*\Dcur}{(i_*\pi^*\Dcur)(\theta)},\qquad
 \supp Q=E,\qquad Q(\theta)=1 .
\]

By Chow's theorem~\cite{Chow} (see, e.g., Demailly~\cite[Chapter~II,
Theorem~(8.10)]{DemaillyBook}), $W$ is algebraic. For $\dim W\ge2$,
the projective dimension theorem~\cite[Chapter~I, Theorem~7.2]{Hartshorne}
gives $W\cap D\ne\varnothing$, since $\{\ell_1=\ell_2=0\}$ has
codimension two.
\end{proof}

\begin{proof}[Proof of Theorem~\ref{thm:A}]
Take $S,E,D,Q$ as in Lemma~\ref{lem:fano-geometry} for the given
K\"ahler form $\theta$ and fix $f\ge0$ smooth with zero set $E$
(Section~\ref{subsec:zero-sets}). By Proposition~\ref{prop:lifespan},
\[
 T_\varepsilon=\varepsilon,\qquad
 \lim_{t\uparrow\varepsilon}\Vol_t(C)=\int_C f\theta>0
\]
for every compact irreducible curve $C$, since $E$ contains no such curve.

By Proposition~\ref{prop:local}, there are a neighborhood $V$ of $D$ and
$0<\varepsilon_D\le1$ such that $\omega_\varepsilon(t)\ge C_D^{-1}\theta$
on $V$ for $0\le t<\varepsilon<\varepsilon_D$.
If $\dim_\CC W=p\ge2$, then $W\cap D\ne\varnothing$ by
Lemma~\ref{lem:fano-geometry}(2). Since $W_{\reg}$ is dense in $W$,
$W_{\reg}\cap V$ contains a nonempty open subset. By Lemma~\ref{lem:fano-volume},
\begin{equation}\label{eq:fano-positive}
 \lim_{t\uparrow\varepsilon}\Vol_t(W)
 \ge\frac{C_D^{-p}}{p!}\int_{W_{\reg}\cap V}\theta^p>0 .
\end{equation}
The same $\varepsilon_D$ works for all $W$, so $\Sigma'_\varepsilon=\varnothing$.

Equations \eqref{eq:ricci-convention} and \eqref{eq:blowup} give
$E\subseteq\Sigma_\varepsilon$. For each $a>0$, apply
Proposition~\ref{prop:local} on $\{x:d_\theta(x,E)\ge a\}$ to obtain
\[
 E\subseteq\Sigma_\varepsilon\subset\{x:d_\theta(x,E)<a\}
 \qquad(0<\varepsilon<\varepsilon(a)).
\]
This proves $d_{\mathrm H,\theta}(\Sigma_\varepsilon,E)\to0$ as
$\varepsilon\downarrow0$.

By Proposition~\ref{prop:local}, $D\cap\Sigma_\varepsilon=\varnothing$
for small $\varepsilon$. Since $D\cap S=\pi^{-1}([1:0:0])\ne\varnothing$
by \eqref{eq:fano-ED}, we have $\Sigma_\varepsilon\cap S\subsetneq S$.
Suppose for contradiction that $\Sigma_\varepsilon$ is analytic.
On the irreducible surface $S$ this gives
\[
 3\le\dim_{\RR}(\Sigma_\varepsilon\cap S)\le2,
\]
a contradiction. The lower bound comes from the hypersurface patch in $E$,
the upper bound from proper analyticity in $S$.
\end{proof}

\begin{remark}
The threshold $\varepsilon_L$ in Proposition~\ref{prop:local} depends
on $L$. For $X=\PP^2$ and $E=Z$, our argument does not determine
whether $\Sigma_\varepsilon=Z$ for all sufficiently small $\varepsilon$.
\end{remark}

\section{Prescribing the collapsing locus on a projective threefold}
\label{sec:threefold}

\subsection{The metric and the circle equation}

Colbrook~\cite[proof of Theorem~1.1]{Colbrook2026} uses a block diagonal
metric on $\PP^1\times E$, with $E$ elliptic, to obtain a scalar equation on $E$.
For the initial metric \eqref{eq:Binitial}, write
\[
 U_\gamma=\sqrt{-1}\,\theta_\gamma\wedge\bar\theta_\gamma,\quad
 V=\sqrt{-1}\,\nu\wedge\bar\nu,\quad \eta_1=\sqrt{-1}\,dz_1\wedge d\bar z_1 .
\]
On $\PP^1$ put $\eta_\varphi=\sqrt{-1}\partial\varphi\wedge\bar{\partial}\varphi$
and $C_\varphi=\int_{\PP^1}\eta_\varphi>0$, since $\varphi$ is nonconstant.
For $b:[0,1)\times S^1\to(0,\infty)$ set
\begin{equation}\label{eq:Bmetric}
 \omega_\gamma(t)=(1-t+f)\sigma+hU_\gamma+Lb(t,y)V,
 \qquad b(0,\cdot)=1.
\end{equation}
In a local coordinate $z$ on $\PP^1$,
$dz\wedge\theta_\gamma\wedge\nu=dz\wedge dz_1\wedge dz_2$.
Thus \eqref{eq:Bmetric} is positive, and with $d\mu=L\sigma\wedge \eta_1\wedge V$
and $\Ric(\sigma)=\sigma$ we obtain
\begin{equation}\label{eq:Bdensity}
 \begin{aligned}
 \omega_\gamma(t)^3/3!&=(1-t+f)hb\,d\mu,\\
 \Ric(\omega_\gamma(t))&=\sigma-\sqrt{-1}\partial\bar{\partial}\log((1-t+f)hb).
 \end{aligned}
\end{equation}
Each local lift of $y$ is pluriharmonic with $2\partial y=\nu$. Hence
\[
 \sqrt{-1}\partial\bar{\partial}\psi(y)=\tfrac14\psi''(y)V
 \quad(\psi\in C^\infty(S^1)),\qquad
 \partial_t\omega_\gamma=-\sigma+L(\partial_t b)V .
\]
Substitution in \eqref{eq:CR} gives
\begin{equation}\label{eq:Bcircle}
 \partial_t b=k(\log b)_{yy}+kH,\qquad
 H=\partial_y^2\log((1-t+f)h),\qquad k=(4L)^{-1}.
\end{equation}

\begin{lemma}\label{lem:Bcircle}
There is $k_0=k_0(u_K)>0$ such that for $0<k\le k_0$,
\eqref{eq:Bcircle} with $b(0,\cdot)=1$ has a unique smooth positive
solution on $[0,1)\times S^1$. With $dy$ of mass one,
\[
 \tfrac12\le b\le\tfrac32,\qquad \int_{S^1}b(t,y)\,dy=1.
\]
The solution is uniformly Lipschitz in space and $1/2$-H\"older in time.
As $t\uparrow1$, it converges uniformly on $S^1$ to a function $b_1$,
and in $C^\infty$ on compact subsets of $S^1\setminus K$.
\end{lemma}

\begin{proof}
Put $s=1-t$. Since $f=u_K^4$ and $h=(1+f)^{-1}$,
\[
 \begin{aligned}
 |f^{(j)}|&\le C f^{1-j/4} &&(1\le j\le3),\\
 |\partial_y^j\log(s+f)|
 &\le C\sum_{m=1}^j \frac{f^{m-j/4}}{(s+f)^m}\le C s^{-j/4}
 &&(j=2,3).
 \end{aligned}
\]
Consequently, in the supremum norm on $S^1$,
\begin{equation}\label{eq:Bforcing}
 \|H(t)\|_\infty\le C_2s^{-1/2},\qquad
 \|H_y(t)\|_\infty\le C_3s^{-3/4},
\end{equation}
where $C,C_2,C_3$ depend only on $\|u_K\|_{C^3}$ and $C_2,C_3\ge1$.

Take $k_0=(4C_2)^{-1}$. For $w=\log b$, $a=k/b$, the equation
$\partial_t w=a(w_{yy}+H)$ is uniformly parabolic near $w(0)=0$.
Quasilinear parabolic theory gives a unique local solution
(see, e.g., Lieberman~\cite{Lieberman}). The maximum principle
and periodicity give
\[
 \|b(t)-1\|_\infty\le k\int_0^t\|H(\tau)\|_\infty\,d\tau\le2kC_2\le\tfrac12,
 \qquad \frac{d}{dt}\int_{S^1}b\,dy=0.
\]
For $q=w_y$,
\[
 \partial_t q=aq_{yy}-aqq_y-aHq+aH_y,\qquad q(0)=0,\qquad 2k/3\le a\le2k .
\]
For $M(t)=\|q(t)\|_\infty$, the maximum principle at extrema of $\pm q$
gives the upper right derivative bound
\[
 D^+M(t)\le 2k\bigl(\|H(t)\|_\infty M(t)+\|H_y(t)\|_\infty\bigr).
\]
By Gr\"onwall's inequality and \eqref{eq:Bforcing},
\[
 \|q(t)\|_\infty
 \le 2k\exp\!\left(2k\int_0^t\|H\|_\infty\,d\tau\right)
       \int_0^t\|H_y\|_\infty\,d\tau
 \le 8kC_3 e^{4kC_2}.
\]

For $A_rg(y)=r^{-1}\int_0^r g(y+z)\,dz$ and $0<r\le1$,
$b_y=bq$ and $\partial_t b=kq_y+kH$ give
\[
 \|b-A_rb\|_\infty\le r\|b_y\|_\infty,\qquad
 \partial_t A_rb(t,y)=\frac{k}{r}\bigl(q(t,y+r)-q(t,y)\bigr)+kA_rH(t,y).
\]
For $0\le t<t'<1$ in the existence interval, take $r=\sqrt{\Delta}$,
$\Delta=t'-t$. Then
\begin{equation}\label{eq:Btime}
 \|b(t')-b(t)\|_\infty
 \le C\left(r+\frac{\Delta}{r}+\int_t^{t'}(1-\tau)^{-1/2}\,d\tau\right)
 \le C\sqrt\Delta,\qquad C=C(k,\|u_K\|_{C^3}).
\end{equation}

Fix $\alpha=1/2$. The space and time bounds give a uniform
$C^{\alpha,\alpha/2}$ bound for $a$. Wherever $H$ is smooth up to the
terminal time, interior Schauder estimates for $\partial_t w-aw_{yy}=aH$
(see, e.g., Lieberman~\cite{Lieberman}) and differentiation on smaller
cylinders bound every spatial derivative of $\partial_t b$.

Suppose for contradiction that the maximal time $T_*<1$. Since
$1-t+f\ge1-T_*$, the estimates give, for $m\ge0$,
\[
 \sup_{T_*/2\le t<T_*}\|\partial_t b(t)\|_{C^m(S^1)}\le C(m,k,u_K,T_*).
\]
The resulting smooth limit satisfies $b(T_*)\ge1/2$, so short-time
existence contradicts maximality.

By \eqref{eq:Btime}, $b(t)$ has a uniform limit $b_1$ as $t\uparrow1$.
For $I\Subset I'\Subset S^1\setminus K$, $\inf_{I'} f>0$ and the same
estimates give
\[
 \sup_{1/2\le t<1}\|\partial_t b(t)\|_{C^m(I)}\le C_m,\qquad
 \|b(t)-b_1\|_{C^m(I)}\le C_m(1-t),\qquad C_m=C(m,k,u_K,I,I').
\]
\end{proof}

\subsection{Singularities and fiber areas}\label{subsec:B-loci}

For $p\in A$ let $j_p(z)=p+([z],[-z])$, $z\in\CC$. The real direction
of $j_p$ covers the antidiagonal circle. Its imaginary direction has
irrational slope $-1/\sqrt2$ in the two period-one coordinates of the
imaginary torus. Thus
\[
 \overline{j_p(\CC)}=y_A^{-1}(y_A(p))\cong(S^1)^3 .
\]

\begin{lemma}\label{lem:Bsections}
The positive-dimensional compact irreducible analytic subsets of $M$ contained
in $y^{-1}(K)$ are precisely the fibers $F_p$ with $p\in B_K$.
\end{lemma}

\begin{proof}
For $W$ as in the lemma, Remmert's proper mapping theorem
(see, e.g., Demailly~\cite[Chapter~II, Theorem~(8.8)]{DemaillyBook})
gives an irreducible analytic image $C=\pr_A(W)\subset B_K\subsetneq A$.
Thus $\dim_\CC C\le1$.

Suppose for contradiction that $C$ is a curve, with normalization
$g:\widehat C\to C$. Since $K$ omits a point of $S^1$, $y_A\circ g$
has a real lift $u$. It is locally the real part of a holomorphic
function, hence harmonic on the compact Riemann surface $\widehat C$. Thus
\[
 u=\mathrm{constant},\qquad g^*\nu=2\partial u=0 .
\]

At $p\in C_{\reg}$ the curve is locally a disc in $z_1+z_2=\mathrm{constant}$.
Thus $j_p^{-1}(C)$ contains a disc and, by the identity theorem, equals $\CC$.
Since $C$ is closed,
\[
 (S^1)^3\cong y_A^{-1}(y_A(p))=\overline{j_p(\CC)}\subset C ,
\]
which contradicts $\dim_{\RR}C=2$.

Thus $C=\{p\}$ for some $p\in B_K$. Since $W\subset F_p\cong\PP^1$
has positive dimension, $W=F_p$. Conversely, every such fiber lies in $y^{-1}(K)$.
\end{proof}

\begin{proposition}\label{prop:Bflow}
For $L\ge(4k_0)^{-1}$, the metrics \eqref{eq:Bmetric} solve
\eqref{eq:CR} with Hermitian initial metric $\omega_{\gamma,0}$ and satisfy
\[
 T=1,\qquad \Sigma=y^{-1}(K),\qquad
 \Sigma'_\gamma=\bigcup_{p\in B_K\cap\gamma^{-1}(0)}F_p.
\]
The set $\Sigma$ is nonanalytic. At each $t<1$ the volume form
and Chern--Ricci form are independent of $\gamma$, and the common
limiting total volume is positive.
\end{proposition}

\begin{proof}
Lemma~\ref{lem:Bcircle} gives the same $b$ in \eqref{eq:Bcircle} for
all $\gamma$. Thus \eqref{eq:Bmetric} solves \eqref{eq:CR}, and
both forms in \eqref{eq:Bdensity} are independent of $\gamma$. As $t\uparrow1$,
\[
 \omega_\gamma(t)\longrightarrow f\sigma+hU_\gamma+Lb_1V
 \quad\text{in }C^0(M)\text{ and }C^\infty_{\mathrm{loc}}(M\setminus y^{-1}(K)).
\]
The limit is positive on $M\setminus y^{-1}(K)$.

At $x\in y^{-1}(K)$ choose $0\ne v\in\ker\theta_\gamma\cap\ker\nu
\subset T_x^{1,0}M$. The coframe $(dz,\theta_\gamma,\nu)$ gives
$dz(v)\ne0$. Since $f(x)=0$ and $V(v,\bar v)=0$, \eqref{eq:Bdensity} gives
\begin{equation}\label{eq:Bcurv}
 \frac{\Ric(\omega_\gamma(t))(v,\bar v)}{\omega_\gamma(t)(v,\bar v)}
 =\frac{\sigma(v,\bar v)}{(1-t)\sigma(v,\bar v)}=\frac1{1-t}.
\end{equation}
By \eqref{eq:ricci-convention},
$|\RmCh|_{\omega_\gamma(t)}(x)\ge1/(\sqrt3(1-t))$. Hence
$T=1$ and $\Sigma=y^{-1}(K)$. This proper subset contains a real
hypersurface $y^{-1}(a)$ for $a\in K$, so it is nonanalytic.

Set $D=\int_M d\mu$. Translation invariance on $A$ gives
$y_*d\mu=D\,dy$. Since $b_1\ge1/2$ and $f>0$ on $S^1\setminus K$,
\eqref{eq:Bdensity} yields
\begin{equation}\label{eq:Bvolumelimit}
 V_*=\lim_{t\uparrow1}\Vol_t(M)
 =D\int_{S^1}fhb_1\,dy\ge\tfrac12D\int_{S^1}fh\,dy>0 .
\end{equation}

By \eqref{eq:general-inclusion} and Lemma~\ref{lem:Bsections}, only
fibers $F_p$ with $p\in B_K$ can collapse. On $F_p$,
$\nu=0$ and $\theta_\gamma=\gamma(p)\partial\varphi$, so
\begin{equation}\label{eq:Barea}
 \int_{F_p}\omega_\gamma(t)
 =4\pi(1-t+f(y_A(p)))+h(y_A(p))|\gamma(p)|^2 C_\varphi .
\end{equation}
The limit vanishes exactly for $p\in B_K\cap\gamma^{-1}(0)$.
\end{proof}

\subsection{Gauduchon initial metrics}

The three summands in \eqref{eq:Binitial} have rank one.
Using $(1+f)h=1$ and $\sigma\wedge U_\gamma=\sigma\wedge \eta_1$, we obtain
\begin{equation}\label{eq:Binitial-square}
 \tfrac12\omega_{\gamma,0}^2
 =\sigma\wedge \eta_1+L(1+f)\sigma\wedge V+LhU_\gamma\wedge V.
\end{equation}

\begin{lemma}\label{lem:Bgauduchon}
If $\gamma=c\circ y_A$ for $c\in C^\infty(S^1,\RR)$,
then $\omega_{\gamma,0}$ is Gauduchon.
\end{lemma}

\begin{proof}
Since $\nu=2\partial y$ and $V=\sqrt{-1}\nu\wedge\bar\nu$ is closed,
for every smooth circle function $\psi$ and every $(1,1)$-form $\beta$,
\[
 \partial\bar{\partial}(\psi(y)\beta\wedge V)
 =\psi(y)\partial\bar{\partial}\beta\wedge V .
\]
For $\gamma=c\circ y_A$ we have
\[
 U_\gamma=\eta_1+\sqrt{-1}\,c(y)
  \bigl(dz_1\wedge\bar{\partial}\varphi
       +\partial\varphi\wedge d\bar z_1\bigr)+c(y)^2\eta_\varphi .
\]
The mixed forms are $\partial\bar{\partial}$-closed by
$\partial^2=\bar{\partial}^2=0$. The forms $\eta_1,\sigma$ are closed, as is
the top-degree form $\eta_\varphi$ on $\PP^1$. Applying the first identity to
\eqref{eq:Binitial-square} gives $\partial\bar{\partial}\omega_{\gamma,0}^2=0$.
\end{proof}

\begin{proposition}\label{prop:Bgauduchon-converse}
If the initial metric \eqref{eq:Binitial} is Gauduchon, then its
real coefficient $\gamma$ has the form $c\circ y_A$ for some
$c\in C^\infty(S^1,\RR)$. For each fixed $L\ge(4k_0)^{-1}$, the sets
$\{p\in A:F_p\text{ collapses}\}$ obtained as $c$ varies are precisely
\[
 y_A^{-1}(H),\qquad H\subseteq K\text{ closed}.
\]
\end{proposition}

\begin{proof}
Put $F=h\gamma^2$ on $A$, with $h$ evaluated at $y_A$.
Since $U_\gamma|_{F_p}=\gamma(p)^2\eta_\varphi$, integrating
\eqref{eq:Binitial-square} over the fibers gives
\begin{equation}\label{eq:Bfiber-integral}
 (\pr_A)_*(\omega_{\gamma,0}^2/2)
 =4\pi \eta_1+4\pi L(1+f)V+LC_\varphi F V .
\end{equation}
Since $d\eta_1=dV=0$ and $df\wedge V=0$, the Gauduchon condition gives
\[
 0=(\pr_A)_*\bigl(\sqrt{-1}\partial\bar{\partial}\omega_{\gamma,0}^2/2\bigr)
   =LC_\varphi\sqrt{-1}\partial\bar{\partial}F\wedge V .
\]
As $LC_\varphi>0$, integration by parts on $A$ gives
\[
 0=-\int_A F\sqrt{-1}\partial\bar{\partial}F\wedge V
 =\int_A(\partial F\wedge\nu)\wedge\overline{(\partial F\wedge\nu)} .
\]
The integrand is nonnegative, so $\partial F\wedge\nu=0$ pointwise.
Since $F$ is real and $\nu$ annihilates the leaf tangents,
$d(F\circ j_p)=0$. By the leaf closure in Section~\ref{subsec:B-loci},
\[
 F(q)=F(p),\qquad \gamma(q)^2=\frac{F(p)}{h(y_A(p))}
 \qquad\bigl(y_A(q)=y_A(p)\bigr).
\]
Each level is connected, so the real function $\gamma$ is constant there.
The smooth section $s\mapsto([s],0)$ gives $c(s)=\gamma([s],0)$ and
$\gamma=c\circ y_A$.

By \eqref{eq:Barea}, the collapsing fibers have parameter set
$y_A^{-1}(K\cap c^{-1}(0))$. For any closed $H\subseteq K$, take
$c=u_H$ from Section~\ref{subsec:zero-sets}. Lemma~\ref{lem:Bgauduchon}
then gives a Gauduchon metric with parameter set $y_A^{-1}(H)$.
\end{proof}

\begin{proof}[Proof of Theorem~\ref{thm:B}]
For $L\ge L_0=(4k_0)^{-1}$, Proposition~\ref{prop:Bflow} gives the
flow assertions. Lemma~\ref{lem:Bgauduchon} and
Proposition~\ref{prop:Bgauduchon-converse} give the characterization
of the Gauduchon initial metrics and their collapsing loci.
\end{proof}

\section*{Funding}
\begingroup
\setlength{\emergencystretch}{4em}

Kefeng Liu is supported by the National Key
Research and Development Program of China (Grant No.~2024YFA1013201),
the Natural Science Foundation of Chongqing (Grant No.~CSTB2024NSCQ-LZX0040),
and the Special Project of Chongqing Municipal Science and Technology Bureau
(Grant No.~2025CCZ015).

Yang Shen is supported by the National Natural
Science Foundation of China (Grant No.~12101302) and the Natural Science
Foundation of Chongqing, China (Grant Nos. CSTB2023NSCQ-LZX0042 and
CSTB2024NSCQ-LZX0040).

Liangdi Zhang is supported by the National Natural
Science Foundation of China (Grant No.~12601080), the General Program of
the Natural Science Foundation of Chongqing (Grant No.~CSTB2026NSCQ-GPX1340),
the Scientific Research Foundation of Chongqing University of Technology
(Grant No.~2026ZDZ012), the Youth Project of the Science and Technology
Research Program of Chongqing Education Commission of China
(Grant No.~KJQN202601108) and the Chongqing Natural Science Foundation
Innovation and Development Joint Fund (Grant No.~CSTB2025NSCQ-LZX0059).
\par\endgroup

\section*{Declaration of competing interest}
The authors declare that they have no known competing financial interests
or personal relationships that could have appeared to influence the work
reported in this paper.

\section*{Data availability}
No data were used for the research described in this article.

\section*{Declaration of AI use}
The mathematical ideas and results of this paper are due to the authors.
AI tools were used to assist with the organisation and editing of the
exposition and to check computations. The authors have verified all
mathematical content and take full responsibility for it.

\end{document}